\documentclass[12pt,a4paper]{amsart}%
\usepackage{imakeidx}
\usepackage{amsmath}
\usepackage{fullpage}
\usepackage{comment}
\usepackage{MyCommA}
\usepackage[final]{pdfpages}
\usepackage{tikz-cd}

\newcommand{\Rami}[1]{{{#1}}}
\newcommand{\RamiA}[1]{{{#1}}}

\newcommand{\GenRed}[1]{{{#1}}}
\newcommand{\RamiB}
[1]{{{#1}}}
\newcommand{\RamiC}
[1]{{{#1}}}
\newcommand{\RamiD}
[1]{{{#1}}}
\newcommand{\RamiE}
[1]{{{#1}}}
\newcommand{\RamiF}
[1]{{{#1}}}

\newcommand{\Dima}[1]{{{#1}}}

\newcommand{\EitanC}[1]{{{#1}}}
\newcommand{\EitanD}[1]{{{#1}}}

\newcommand{\NextVer}[1]{}

\newcommand{\noleft}{\left.\kern-\nulldelimiterspace}

\newcommand{\lam}{\lambda}

\begin{document}
	
	\author[Aizenbud]{Avraham Aizenbud}
	\address{Avraham Aizenbud,
		Faculty of Mathematical Sciences,
		Weizmann Institute of Science,
		76100
		Rehovot, Israel}
	\email{aizenr@gmail.com}
	\urladdr{https://www.wisdom.weizmann.ac.il/~aizenr/}
	
	\author[Gourevitch]{Dmitry Gourevitch}
	\address{Dmitry Gourevitch,
		Faculty of Mathematical Sciences,
		Weizmann Institute of Science,
		76100
		Rehovot, Israel}
	\email{dimagur@weizmann.ac.il}
	\urladdr{https://www.wisdom.weizmann.ac.il/~dimagur/}

\author[Kazhdan]{David Kazhdan}
	\address{David Kazhdan,
    Einstein Institute of Mathematics, Edmond J. Safra Campus, Givaat Ram The
Hebrew University of Jerusalem, Jerusalem, 91904, Israel}
	\email{david.kazhdan@mail.huji.ac.il}
	\urladdr{https://math.huji.ac.il/~kazhdan/}
	
\author[Sayag]{Eitan Sayag}
	\address{Eitan Sayag,
    Department of Mathematics, Ben Gurion University of the Negev, P.O.B. 653,
Be’er Sheva 84105, ISRAEL}
	\email{eitan.sayag@gmail.com}
	\urladdr{www.math.bgu.ac.il/~sayage}

	\date{\today}
	

	%
	%
	%
	%
	%
	%
	%
	%


    

\title{Truncated orbital integrals bound the character for tempered representations of $\bfG(\F_{\ell}((t)))$}
\maketitle
\begin{abstract} 
We prove that if the truncated orbital integral of a matrix coefficient of a tempered irreducible representation $\pi$ of a reductive group $G$ \GenRed{with simply connected derived group} over a non-Archimedean local field $F$ is in $L^t_{loc}(G)$ then
the 
character of $\pi$ is in $L^s_{loc}(G)$ for all $s<t$.

An analogue of this result (without the truncation of the orbital integrals), restricted to cuspidal representations, in the case when $char(F)=0$ was proven in \cite{HC_VD}. Such an analogue was also proven in \cite{AGKS_orb} for cuspidal representations in the case $G=\GL_n$ for arbitrary characteristic of $F$.
\end{abstract}

\tableofcontents 
\section{Introduction}
Let $\mdef[nbfG]{\bfG}$ be a connected reductive group defined over a non-Archimedean local field $\mdef[nF]{F}$ of arbitrary characteristic.
\GenRed{We assume that the derived group of $\nbfG$ is simply connected.}
Let $\mdef[nG]{G}:=\bfG(F)$.

For a function $f$ on $\nG$ we introduce the notion of its \tdef[truncorbint]{truncated orbital integral} \EitanD{$\Omega_{[a]}(f)$ (see \Cref{ssec:intro.not} below).} 
Informally, this is a function on the regular semisimple locus $G^{rss}$ whose value at a point $x$ is the integral of $f$ over a ball in the orbit of $x$. The radius of the ball depends \EitanD{linearly (on a logarithmic scale)} on the size of $x$ and on the valuation of the discriminant of $x$. The parameter \EitanD{$a$} encodes this dependence. 
We explain in \Cref{ssec:intro.not} how we normalize the measure on the orbit.

The main result of this paper is a bound on the character of an irreducible tempered representation $\pi$ of $\nG$ in terms of the \truncorbint\ of the absolute value of a matrix coefficient of $\pi$. See \Cref{thm:A} below. We also give another version of this result, in which the integral over balls in the orbit is replaced by an integral (of the adjoint action) over balls in $\nG$. See \Cref{thm:B} below.
These two integrals are related by virtue of \Cref{thm:C} below.

\subsection{Notation}\label{ssec:intro.not}
For a rigorous formulation of the main results we will need some notation.
Denote
\begin{itemize}
    \item $\mdef[nDelta]{\Delta}\in O_{\nbfG}(\nbfG)$ -- the Weyl discriminant.
\item $\mdef[nmuG]{\mu_G}$ -- a fixed Haar measure on $\nG$.
    \item $\mdef[ncI]{\cI}:\nbfG\to SL_{\mdef[nN]{N},\nF}$ -- a fixed embedding of algebraic groups.
    \item \RamiE{For $g\in G$ denote}\footnote{\RamiE{Note that the choice of the constant $3$ is rather arbitrary. In principle one could choose any positive constant, however, a smaller constant could lead to unnecessary  complications in the formulations of the main results below.}}    $$\RamiE{\|g\|:=\max(3,|\ncI(g)_{ij}|).}$$
    \item \RamiE{For any regular semi-simple $x\in G$ denote by   $\mdef[nmuGorb]{\mu_{G\cdot x}}$ the measure on the orbit $G\cdot x$ induced by $\mu_G$ and by the Haar measure $\mdef[nmuGx]{\mu_{G_x}}$ 
     on the centralizer $\mdef[nGx]{G_x}$, normalized on the maximal compact subgroup of $G_x$.}
    \item \RamiE{
    For an $a\in \Z_{>0}$, $x\in G$ as above, and $f\in C^\infty(G)$  denote
    $$\mdef[nOmegaa]{\Omega_{[a]}}(f)(x)=\int_{\{gxg^{-1}\,:\,\|g\|\leq \max(\|x\|,|\Delta(x)|^{-1})^a\}}f(y)\, 
    dy,$$
    where the integral is taken w.r.t. the measure $\mu_{G\cdot x}$.
    }
    \end{itemize}
\subsection{Main results}

\begin{introtheorem}[\Cref{thm:A.bud}]\label{thm:A}
        Let $\pi$ be an irreducible tempered representation of $\nG$.  Let $m$ be a matrix coefficient of $\pi$ with $m(1)\neq 0$. 
        Then there is \RamiE{$a\in \Z_{>0}$}
        s.t.  
        for any $t'<t\in (1,\infty)$ if $$\nOmegaa(|m|)\in L^t_{loc}(\nG)$$
        then 
        $$\chi_\pi\in L^{t'}_{loc}(\nG).$$
\end{introtheorem}

The proof of this theorem is based on an analogous theorem in which the integral over balls in the orbit is replaced by an integral (of the adjoint action) over balls in $\nG$. In order to formulate it we make the following:
\begin{notation}
$ $
\begin{itemize}
\item  \Rami{Let} $\mdef[nGad]{G^{ad}}:=\nG/{\cZ(\nG)}$ where $\mdef[ncZ]{\cZ}$ denotes the center of  a group.
\item  Fix a Haar measure $\mdef[nmuGad]{\mu_{G^{ad}}}$ on $\nGad$.
\item \RamiE{
    For an $a\in \Z_{>0}$, a regular semi-simple $x\in G$, and $f\in C^\infty(G)$  denote
    $$\mdef[nAa]{\cA_{[a]}}(f)(x)=\int_{\{[g]\in G^{ad}\,:\,\|g\|\leq \max(\|x\|,|\Delta(x)|^{-1})^a\}}f(gxg^{-1} )\, 
    d[g],$$
    where the integral is taken w.r.t. the measure $\nmuGad$.
    }

\end{itemize}
    
\end{notation}

\begin{introtheorem}[\Cref{thm:B.bud}]\label{thm:B}
        Let $\pi$ be an irreducible tempered representation of $\nG$.  Let $m$ be a matrix coefficient of $\pi$ with $m(1)\neq 0$. Then there is \RamiE{$a \in \Z_{>0}$}  s.t.  
        for any $t\in (1,\infty)$ if $$\nAa(|m|)\in L^t_{loc}(\nG)$$
        then 
        $$\chi_\pi\in L^{t}_{loc}(\nG).$$
\end{introtheorem}

Finally, Theorems \ref{thm:A} and \ref{thm:B} are related in view of the following:
\begin{introtheorem}[\Cref{thm:C.bud}]\label{thm:C}
Let $f\in C^\infty(\nG)$ be a non-negative function.
 Then for any \RamiE{$a\in \Z_{>0}$} there is 
\RamiE{$b\in \Z_{>0}$}
s.t. \RamiE{for any regular semi-simple $x\in G$ we have}
\RamiE{
  $$\nAa(f)(x)\leq \ln^b(\max(\|x\|,|\Delta(x)|^{-1}))\cdot \nOmegaa[\Omega_{[ab]}](f)(x). $$}
\end{introtheorem}

\GenRed{
\begin{remark}
Our assumption that $[\bfG,\bfG]$ is simply connected is not significant. We introduced it in order to simplify the notion of orbital integral, since otherwise $\bfG_x$ might not be a torus, and might not have a unique compact subgroup. It is possible to adapt the main results for the general case. However, it is not needed for most of the applications, since thanks to the fact that any connected reductive group admits a $z$-extension by a group with simply connected derived group (see \cite[Lemma 1.1(1)]{Kot82}), one can reduce most of the questions in representation theory of a connected reductive group to questions in representation theory of a connected reductive group with simply connected derived group.

In particular, this holds for the planned applications described in \S\ref{ssec:background} below.
\end{remark}
}

\subsection{Background and motivation}\label{ssec:background}

When the characteristic of $\nF$ is zero and the representation $\pi$ is cuspidal, a version of \Cref{thm:A} without the truncation was proven in \cite[page 102]{HC_VD}\footnote{This is an immediate corollary of the 3rd displayed formula in \cite[page 102]{HC_VD} together with the first equality in (ii) in that page.}. This was an important step in the proof of Harish-Chandra's integrability theorem: {\it ``The character of an irreducible cuspidal representation of a $p$-adic reductive group is given by a locally integrable function"}, {\cite{HC_VD}}. 

For arbitrary characteristic such a version was proven for cuspidal representations of $GL_n(\nF)$ in \cite{AGKS_orb}. This was an important step in the proof of the positive characteristic counterpart of Harish-Chandra's integrability theorem for cuspidal representations of $GL_n(\nF)$. See \cite{AGKS2,AAGKS}.

In a sequel work \cite{AGKS_int} we use \Cref{thm:A} in order to prove the positive characteristic counterpart of Harish-Chandra's integrability theorem for arbitrary irreducible representations, under some assumptions on the group $\nG$. We believe that these assumptions are in fact void, and we already know that they are satisfied for $GL_n$ and for some other groups.
\subsection{\RamiE{More notations}}
\RamiE{For a discussion of the main idea of the paper we will need some further notations. Denote:} 
\begin{itemize}
        \item $\mdef[nGrss]{G^{rss}}$ -- the locus of regular semisimple elements.
    \item $\mdef[novzeroG]{ov^0_{G}}:G\to \Z_{\geq 0}$ 
    defined by     $$ov^0_G(g):=-\min(\Rami{0},\min_{ij}val_F(\ncI(g)_{ij})).$$

        \item $\mdef[novGrss][ov^0_{G^{rss}}]{\RamiC{ov^0_{G^{rss}}}}:\nGrss\to \Z_{\geq 0}$ 
        defined by $$\RamiC{\novGrss}(g):=\max(\novzeroG(g),val(\nDelta(g))).$$

\end{itemize}

\subsection{The main tools}
The proofs in this paper are based on the following results:
\begin{itemize}
    \item An effective and explicit version of the Kazhdan--Yom-Din formula (\Cref{thm:KY}):\\
    This is a formula that expresses the value of the character of a tempered representation $\pi$ on a given test function as a combination of averages of a matrix coefficient $m$ of $\pi$. The size of the balls over which one averages depends linearly on the depth of $m$ (on a logarithmic scale).
    \item An effective version of Harish-Chandra's smoothness (\Cref{thm:eff.sm}):\\
    This result states that the character of an irreducible representation is constant on balls in $\nGrss$ whose (\Rami{negative log of the}) radius depends linearly on $\novGrss$ of their centre.
\end{itemize}
\subsection{Ideas of the proofs}
\subsubsection{Idea of the proof of \Cref{thm:B}}
The main part of the paper is the proof of \Cref{thm:B}. For it, we introduce the notion of the relative smoothing of a (generalized) function $f$ on $\nG$. See \Cref{ssec:sm} below. Roughly speaking, the relative smoothing $\cS_\beta(f)$ of $f$ at a point $x$ is an average of $f$ over a ball around $x$ whose (inverse) radius depends on $\novGrss(x)$. The dependence is encoded \RamiE{(on a logarithmic scale)} by the parameter $\beta\RamiE{:\N\to \N}$. 

Next we reformulate the above tools in the language of smoothing:
\begin{itemize}
    \item The 
    Kazhdan--Yom-Din formula becomes the equality:
    $$\cS_\beta(\chi_\pi)=\cS_{\beta}\Big(\sum_{i=1}^k \alpha_{i}\cA_{c\beta+i}(m)\Big).$$ 
for some $\alpha_i,c$ and for every $\beta$ that grows fast enough. See \Cref{cor:KY.S.min}.
    \item The 
    Harish-Chandra's smoothness becomes the equality:
    $$\cS_{\beta}(\chi_\pi)=\chi_\pi,$$
    for every $\beta$ that grows fast enough. See \Cref{cor:lim.S}.
\end{itemize}
Combining these two equalities gives the desired bound, since smoothing only decreases the $L^t$-norm.

For technical reasons we prefer not to work with the linear (unbounded) function $\beta$, but to replace it by the bounded function $\min(\beta,N)$  and then take the limit as $N$ goes to infinity.

\subsubsection{Idea of the proof of the rest of the main results}

The two integrals in \Cref{thm:C} can be viewed as integrals of the same function over the same space with respect to different measures. The goal is therefore to bound the ratio of these measures. This boils down to bounding the measure of a ball in the stabilizer $\nGx$, which we do in \Cref{lem:vol} below.

\Cref{thm:A} follows easily from \Cref{thm:B} and \Cref{thm:C}, using H\"older's inequality and the results of \cite{GH_lct_pos}.

\subsection{Structure of the paper}
In \Cref{sec:prelim} we fix our conventions, we record the basic facts on \GenRed{the centralizer of a regular semisimple element and its maximal compact subgroup}
(\Cref{lem:tor}), we recall the scale on $\nG$ of \cite{AGKS_eff_rep} and compare it with 
$\|\cdot \|$ of \Cref{ssec:intro.not}, and we recall the two results that are our input:
the effective version of Harish-Chandra's smoothness (\Cref{thm:eff.sm}) and the effective
version of the Kazhdan--Yom-Din formula (\Cref{thm:KY}).

In \Cref{sec:crit} we prove \Cref{prop:Lt}, a criterion for a generalized function that is a
limit of functions with uniformly bounded $L^t$-norms to lie in $L^t$.

In \Cref{sec:pf.B} we prove \Cref{thm:B}. In \Cref{ssec:sm} we introduce the relative smoothing
operator $\cS_\beta$ (and some other  smoothing operators).
In
\Cref{ssec:KY.S} we reformulate the two input results in the language of smoothing
(\Cref{cor:KY.S.min} and \Cref{cor:lim.S}). In \Cref{ssec:pf.B} we prove
\Cref{thm:B}, after showing in \Cref{lem:contract} that the smoothing operators are
\Dima{non-expansive  on} $L^t$.

In \Cref{sec:pf.C} we prove \Cref{thm:C}. In \Cref{ssec:rho} we write both sides as
integrals over a ball in the orbit against two measures, whose ratio is the function $\rho_{k,x}$. In \Cref{ssec:rho.bnd} we bound $\rho_{k,x}$. 
In \Cref{ssec:pf.C} we deduce
\Cref{thm:C}.

In \Cref{sec:pf.A} we prove \Cref{thm:A}, by combining \Cref{thm:B} with \Cref{thm:C},
H\"older's inequality, and \Cref{lem:ov.Lt}, which states that a polynomial in
$\novGrss$ lies in $L^s_{loc}$ for every $s<\infty$.

In \Cref{sec:app} we recall from \cite[\S 7]{AGKS_eff_rep} the notions of a simple
rectification and of the balls attached to it, and we prove \Cref{lem:shell}, 
\EitanD{which is useful for the analysis of the smoothing operator $\cS_\beta$.}
\subsection{Acknowledgments}
During the preparation of this paper, A.A., D.\nG. and E.S. were partially supported by the ISF grant no. 1781/23. 
D.K. was partially supported by an ERC grant 
101142781.
\EitanD{In addition, E.S. was partially supported by a BSF grant 2022240.}

\section{Preliminaries}\label{sec:prelim}
\subsection{Conventions}
Here we fix general notations and conventions that we will use throughout the paper.

\begin{enumerate}
    \item By a \tdef[variety]{variety} we mean a reduced scheme of finite type over $\nF$. Similarly for an algebraic group.

    \item We will usually denote algebraic \variety[varieties] by bold face letters (such as $\bfX$) and the spaces of their $\nF$-points by the corresponding usual face letters (such as $X:=\bfX(\nF)$). We use the same conventions when we want to interpret vector spaces as algebraic varieties.

    \item We will use the same letter to denote a morphism between algebraic \variety[varieties] and the corresponding map between the sets of their $\nF$-points.
\item Denote by $\mdef[nbarF]{\bar F}$ an algebraic closure of $\nF$ and by $\mdef[nFsep]{F^{sep}}$ a separable closure of $\nF$.
\item We denote by $\mdef[nval]{val}$ the valuation on $\nF$ and on its extensions.

\item When no ambiguity is possible we will denote the adjoint action simply by ``$\cdot$''. Thus, for $x\in \nG$ and a subset $S\subset \nG$ we write $\mdef[ndotaction]{S\cdot x}:=\{gxg^{-1}\,|\,g\in S\}$; in particular $G\cdot x$ is the conjugacy class of $x$. Since the centre acts trivially, the same notation is used for the action of subsets of $\nGad$ on $\nG$.
\item By a representation of an $l$-group we will mean a complex-valued smooth representation.
\item For \RamiF{an  admissible} representation $\pi$ of $\nG$ we denote by $\mdef[ntildepi]{\tilde\pi}$ the contragredient representation, and for $v\in\pi$, $w\in\tilde\pi$ we denote by $\mdef[nmvw]{m_{v,w}}:G\to \C$ the corresponding matrix coefficient. We denote by $\mdef[nchipi]{\chi_\pi}$ the Harish-Chandra character of $\pi$, which is a generalized function on $\nG$.
\item For an open compact subgroup $K<\nG$ we denote by $\mdef[ncH]{\cH}_K(\nG)$ the \tdef[heckealgebra]{Hecke algebra} consisting of compactly supported measures on $\nG$ that are bi-$K$-invariant. We denote by ${\cH(\nG)}:=\bigcup_K \cH_K(\nG)$, the union being taken over all open compact subgroups $K<\nG$.
    \item {We will use the symbol $\mdef[nsubgrp]{<}$ to denote the (not necessarily proper) containment relation for groups}.
    \item \EitanC{For a group $\Gamma$ acting on a space $X$ and $x\in X$ we denote by $\mdef{\Gamma_x}$  the stabilizer of $x$ in $\Gamma$. We will also use a similar notation for algebraic groups.} 
    \GenRed{In this case the stabilizer will be considered as a group scheme, and only if it is reduced it will be considered as an algebraic group.}
\item We will use the words parabolic/Levi to describe subgroups both of algebraic reductive groups and of the groups of their points.

\item 

Several statements in this paper will concern the existence of objects that satisfy some conditions. Sometimes we will want to fix such an object. In these cases 
 we assign a distinct name to the corresponding object inside the formulation of the statement. It is implied that after each such statement we fix such an object and we will refer to it later by this name. Nothing significant will depend on the choices of these objects.
\end{enumerate}

\subsection{\RamiE{Notation}}
\RamiE{In addition to the notation in the introduction, we will use the following notation throughout the paper.}
\begin{itemize}
    \item For $n\in \Z_{\geq 0}$ denote $\mdef[nGzeron]{G_n^0}:=(\novzeroG)^{-1}([0,n])$.

    \item For $n\in \Z_{\geq 0}$ denote  
    $\mdef[nOmegazeron]{\Omega_n^0}: C^\infty(\nG)\to Func(\nGrss,\C)$ by 
    $$\nOmegazeron[\Omega_n^0](f)(x):=\int_{\nGzeron[G_n^0]\cdot x} f|_{\nGzeron[G_n^0]\cdot x}\,\nmuGorb.$$
    \item For $\alpha:\Z_{\geq 0}\to \Z_{\geq 0}$ define  
    $\mdef[nOmegazeroalpha]{\Omega^0_\alpha}: C^\infty(\nG)\to Func(\nGrss,\C)$ by 
    $$\Omega^0_\alpha(f)(x):=\nOmegazeron[\Omega^0_{\alpha(\novGrss(x))}](f)(x).$$

\item \Rami{Let} $\mdef[nell]{\ell}$ be the size of the residue field of $\nF$.

\item Define $\mdef[nGadzeron]{(G^{ad})^0_n}$ to be the image of $\nGzeron[G^0_n]$ under the natural map $G\to \nGad$. 
    \item For $n\in \Z_{\geq 0}$ define the \tdef[avgop]{averaging operator}  $\mdef[ncAzeron]{\cA_n^0}:C^{\infty}(\nG)\to C^{\infty}(\nGrss)$  by 
    $$\cA^0_n(f)(x):=\int_{[g]\in\nGadzeron[(G^{ad})^0_n]}f([g]\cdot x)\,\nmuGad([g]).$$
    \item For $\alpha:\Z_{\geq 0}\to \Z_{\geq 0}$ define $\mdef[ncAzeroalpha]{\cA^0_\alpha}: C^\infty(\nG)\to C^\infty(\nGrss)$ by 
    $$\cA^0_\alpha(f)(x):=\ncAzeron[\cA^0_{\alpha(\novGrss(x))}](f)(x).$$   
\end{itemize}
\subsection{Centralizers of regular semisimple elements}\label{ssec:cent}
\begin{lemma}\label{lem:tor}
$ $
\begin{enumerate}
    \item\label{lem:tor:cpt} For every torus $\bfT\nsubgrp\nbfG$ defined over $\nF$ the group $T:=\bfT(\nF)$ has a
    unique maximal compact subgroup, which we denote by $\mdef[nzeroT]{^0T}$. 
    \item\label{lem:tor:T0}
    \Rami{
    $^0T$ is
    the intersection of the
     kernels of all the unramified characters of $T$.}
    \item\label{lem:tor:cent} \GenRed{For every $x\in \nGrss$ the centralizer $\nbfG_x$ is a maximal torus of $\nbfG$. In particular, by \eqref{lem:tor:cpt}, $\nGx$ has a unique maximal compact subgroup.}
\end{enumerate}
\end{lemma}
\begin{proof}
$ $
\begin{itemize}    \item[\eqref{lem:tor:cpt}-\eqref{lem:tor:T0}] \Dima{Follows from \cite[\S4.3]{Mac17}.}

    \item[\GenRed{\eqref{lem:tor:cent}}] \GenRed{The formation of $\nbfG_x$ commutes with extension of the base field, and $(\nbfG_x)_{\nbarF}$ is smooth by \cite[Remark 1.1.13]{Con}, since $x$ is semisimple. Hence $\nbfG_x$ is smooth, and in particular reduced.

    Since the derived group of $\nbfG$ is simply connected, $(\nbfG_x)_{\nbarF}$ is connected by \cite[Theorem 2.15]{Ste75}. Since $x$ is regular, its identity component is a maximal torus of $\nbfG_{\nbarF}$ by \cite[2.11]{Ste65}. Thus $(\nbfG_x)_{\nbarF}$ is a maximal torus of $\nbfG_{\nbarF}$, that is, $\nbfG_x$ is a maximal torus of $\nbfG$.}
\end{itemize}
\end{proof}

\subsection{\RamiC{The scale on $G^{ad}$}}\label{ssec:scale}
\RamiC{In \cite[Notation 2.2.1(8),(9)]{AGKS_KY} we fixed a special maximal open compact subgroup $G_0\nsubgrp\nG$ and its Moy--Prasad subgroups $\mdef[nGn]{G_{-n}}\nsubgrp G_0$, where $n\in \Z_{>0}$. In \cite[Notation 2.2.1(28)]{AGKS_KY} we fixed an increasing sequence of open compact subsets $\mdef[nGadn]{G^{ad}_n}\subset \nGad$, where $n\in \Z_{\geq 0}$. The subsets $\nGadn$ do not coincide with the subsets $\nGadzeron[(G^{ad})^0_n]$ described above. However, they are weakly equivalent in the following sense (see \Cref{lem:we.eq} below):}
\begin{defn}\label{def:weq}
    \RamiC{Let $(X'_n)_{n\in \Z_{>0}}$ and $(X''_n)_{n\in \Z_{>0}}$ be two increasing sequences of subsets of $\nGad$. We say that they are \tdef[weakequiv]{weakly equivalent} if there is $c\in \Z_{>0}$ s.t. for any $n \in \Z_{>0}$ we have 
    $$X'_{n}\subset X''_{cn}\subset X'_{c^2n}.$$}
\end{defn}
\begin{lemma}[cf. {\cite[Lemmas 2.3.3 and 2.3.4]{AGKS_eff_rep}}]\label{lem:we.eq}
    \RamiC{The sequences $(\nGadn)_{n\in \Z_{>0}}$ and $(\nGadzeron[(G^{ad})^0_n])_{n\in \Z_{>0}}$ 
    are \weakequiv.}
\end{lemma}

The results of this paper are not sensitive to the difference between \RamiC{$\nGadn$ and $\nGadzeron[(G^{ad})^0_n]$}. However, the proof of \Cref{thm:B} uses the results of \cite{AGKS_KY}, \EitanD{that} are sensitive to this difference, so we will prove a version of \Cref{thm:B} for \RamiC{$\nGadn$}. Then we will deduce from it \Cref{thm:B} (with \RamiC{$\nGadzeron[(G^{ad})^0_n]$}). \Rami{Finally we deduce \Cref{thm:C} and \Cref{thm:A} from  \Cref{thm:B}.}

We also make the following definition:
\begin{defn}\label{def: full}
    \RamiC{We define $\mdef[ncAn]{\cA_n},\mdef[ncAalpha]{\cA_\alpha}$ analogously to $\ncAzeron[\cA^{0}_n],\ncAzeroalpha[\cA^{0}_\alpha]$, with $\nGadzeron[(G^{ad})^0_n]$ replaced by $\nGadn$.} Note that we do not change $\novGrss$.
\end{defn}
From now on we will assume that the measures $\nmuG$ and $\nmuGad$ are normalized on $\nGn[G_0]$ and on $G^{ad}_0$ respectively. 
\RamiB{
\subsection{Smoothness of \RamiC{$\Omega^0_n(f)$ and $\Omega^0_\alpha(f)$}}
For completeness, we prove the following:
\begin{lemma}\label{lem:conj.open}
Let $x\in \nGrss$, and let $V\subset \nG$ and $W\subset \nGx$ be open neighbourhoods of $1$ and of $x$ respectively. Then $\{gtg^{-1}\,|\,g\in V,\ t\in W\}$ is a neighbourhood of $x$ in $\nG$.
\end{lemma}
\begin{proof}
By \Cref{lem:tor}\eqref{lem:tor:cent}, $\nGx$ is a Cartan subgroup of $\nG$. By \cite[Part V, Lemma 20]{HC_VD}, the map $\nG\times(\nGx\cap\nGrss)\to\nG$, $(g,t)\mapsto gtg^{-1}$, is submersive, and hence open. This implies the assertion.
\end{proof}

\begin{lemma}\label{lem:Omega.sm}
    Let $f\in C_c^\infty(G)$. Then for any $n,\alpha$
    as in  \Cref{ssec:intro.not}
    we have \RamiC{$$\Omega_n^0(f),\Omega_\alpha^0(f) \in C^\infty(G^{rss}).$$}
\end{lemma}
\begin{proof}
We will prove it only for \RamiC{$\nOmegazeron[\Omega^0_n](f)$. The assertion for $\nOmegazeroalpha[\Omega^0_\alpha](f)$ follows, since $\novGrss$ is locally constant on $\nGrss$.}

For $y\in \nGrss$, by the definition of $\nmuGorb[\mu_{G\cdot y}]$,
\begin{equation}\label{lem:Omega.sm:1}
\RamiC{\nOmegazeron[\Omega^0_n]}(f)(y)=\int_{\RamiC{\nGzeron[G^0_n]}\nG_y/\nG_y}f(gyg^{-1})\,d\bigl(\nmuG/\mu_{\nG_y}\bigr)(g\nG_y),
\end{equation}
and $\mu_{G\cdot y}$ depends only on the orbit $G\cdot y$.

Let $x\in \nGrss$. Fix an open compact subgroup $K<\nG$ s.t.\ $f$ is right $K$-invariant. Since $\RamiC{\nGzeron[G^0_n]}$ is compact and open, there are open subgroups $K_1,K_2<\nG$ s.t.\ $\RamiC{\nGzeron[G^0_n]}K_1=\RamiC{\nGzeron[G^0_n]}$ and $gK_2g^{-1}\subset K$ for every $g\in \RamiC{\nGzeron[G^0_n]}$. Put $$W:=x(\nGx\cap K_2)\cap \nGrss$$ and $$U:=Ad(K_1)(W)=\{ktk^{-1}\,|\,k\in K_1,\ t\in W\}.$$ By \Cref{lem:conj.open}, $U$ is a neighbourhood of $x$. We show that $\RamiC{\nOmegazeron[\Omega^0_n]}(f)$ is constant on $U$.

Let $y\in \nGrss$ and $k\in K_1$. Then $\RamiC{\nGzeron[G^0_n]}\cdot (kyk^{-1})=(\RamiC{\nGzeron[G^0_n]}k)\cdot y=\RamiC{\nGzeron[G^0_n]}\cdot y$, so $\RamiC{\nOmegazeron[\Omega^0_n]}(f)(kyk^{-1})=\RamiC{\nOmegazeron[\Omega^0_n]}(f)(y)$.

Let $t\in W$. Since $\nbfG_x$ is commutative and $t\in \nbfG_x(\nF)$, we have $\nbfG_x\subset\nbfG_t$. Both are maximal tori of $\nbfG$ by \Cref{lem:tor}\eqref{lem:tor:cent}, so $\nbfG_t=\nbfG_x$ and $\nG_t=\nGx$. For $g\in \RamiC{\nGzeron[G^0_n]}$ and $\tau\in \nGx$ we have $x^{-1}t\in K_2$, hence
$$(g\tau)t(g\tau)^{-1}=gxg^{-1}\cdot g(x^{-1}t)g^{-1}\in gxg^{-1}K=(g\tau)x(g\tau)^{-1}K,$$
so $f((g\tau)t(g\tau)^{-1})=f((g\tau)x(g\tau)^{-1})$. 
Therefore, by the definition of $\RamiC{\nOmegazeron[\Omega^0_n]}$ we have 
$$\RamiC{\nOmegazeron[\Omega^0_n]}(f)(t)=\RamiC{\nOmegazeron[\Omega^0_n]}(f)(x),$$
as required.
\end{proof}
}
\subsection{Effective version of Harish-Chandra smoothness}
\begin{theorem}[{\cite[Theorem D]{AGKS_eff_rep}}\RamiC{\footnote{In \cite{AGKS_eff_rep} the function $\max(ov_G,\nval(\nDelta))$ is used in place of $\novGrss$, where $ov_G$ is as in \cite[Notation 2.2.1(28)]{AGKS_eff_rep}. By \Cref{lem:we.eq} \RamiD{this does not effect the result}.}}]\label{thm:eff.sm}
Let $\pi$ be an irreducible representation of $\nG$. Then there is $\mdef[ncreg]{c_{reg}(\pi)}\in \Z_{>0}$ s.t. for any $g\in \nGrss$ the character $\nchipi$ is constant on
$$gG_{-\ncreg[c_{reg}(\pi)] \cdot (\novGrss(g)+1)}.$$
\end{theorem}
\subsection{Effective version of Kazhdan--Yom-Din formula}
In this section we briefly recall the main result of  \cite{AGKS_KY}.

\begin{theorem}[{\cite[Theorem A]{AGKS_KY}}]\label{thm:KY}
Let $\pi$ be an irreducible tempered representation of $\nG$.
Then there exist $r\in \Z_{>0}$, coefficients $\alpha_1,\dots,\alpha_r\in \C$ and a constant $\mdef[nccA]{c_{\cA}}\in \Z_{>0}$ s.t. for any
\begin{itemize}
    \item $n\in \Z_{>0}$,
    \item $v\in \pi^{\nGn[G_{-n}]}$, $w\in \ntildepi^{\nGn[G_{-n}]}$,
    \item $f\in \ncH_{\nGn[G_{-n}]}(\nG)$,
    \item $k> \nccA\cdot n$,
\end{itemize}
we have
$$\sum_{i=1}^r \alpha_i \langle \ncAn[\cA_{k+i}](\nmvw),f\rangle =\langle \nchipi,f\rangle\langle v,w\rangle .$$
\end{theorem}
\section{Criterion for $L^t$}\label{sec:crit}
In this section we introduce a criterion for a generalized function to lie in the $L^t$-space. We will use it in our proof of \Cref{thm:B}.
\begin{prop}\label{prop:Lt}
Let: 
\begin{itemize}
    \item $X$ be an analytic $\nF$-manifold,
    \item $\mu$ be a smooth \RamiF{nowhere vanishing} measure on $X$,
    \item $t\in (1,\infty)$,
    \item $f_i \in L^t(X,\mu)$ for $i\in \Z_{>0}$,
    \item $\xi\in C^{-\infty}(X)$,
    \item $C\in \R_{\geq 0}$.
\end{itemize}
 Assume $$\lim_{i\to \infty} f_i=\xi$$ as generalized functions on $X$, and
 $$\|f_i\|_{L^t(X,\mu)}\leq C.$$
 
Then $\xi\in L^t(X,\Dima{\mu})$ and $$\|\xi\|_{L^t(X,\mu)}\leq C.$$
\end{prop}
\begin{proof}
    It is enough to show that for every compact open $U\subset X$ the restriction $\xi|_U$ is
    represented by a function in $L^t(U,\mu)$ of norm at most $C$. Indeed, $X$ is covered by
    compact open subsets, so $\xi$ is then represented by a function on $X$, and
    $\|\xi\|_{L^t(X,\mu)}$ is the supremum of $\|\xi\|_{L^t(U,\mu)}$ over all the compact open subsets
    $U\subset X$.

    Fix such a $U$. Since $t\in(1,\infty)$ and $\mu(U)<\infty$, the space $L^t(U,\mu)$ is
    reflexive, so the bounded sequence $(f_i|_U)_{i\in \Z_{>0}}$ has a subsequence
    $(f_{i_k}|_U)_{k\in \Z_{>0}}$ that converges weakly to some $h\in L^t(U,\mu)$. By the weak lower
    semicontinuity of the norm, we have
    $$\|h\|_{L^t(U,\mu)}\leq \liminf_{k\to\infty}\|f_{i_k}\|_{L^t(U,\mu)}\leq C.$$

    Let $t'\in(1,\infty)$ be given by $\frac{1}{t}+\frac{1}{t'}=1$ and let $\phi\in C_c^\infty(U)$.
    Then $\phi\in L^{t'}(U,\mu)$, so
    $$\langle \xi,\phi\rangle=\lim_{i\to \infty}\langle f_i,\phi\rangle
    =\lim_{k\to \infty}\langle f_{i_k},\phi\rangle=\int_U h\phi\,\mu .$$
    Thus $\xi|_U$ is represented by $h$.
\end{proof}
\section{Proof of \Cref{thm:B}}
\label{sec:pf.B}
\subsection{Smoothing}\label{ssec:sm}
In this subsection we introduce the notions of \tdef[smoothing]{smoothing} and of \tdef[relsmoothing]{relative smoothing}, and prove the basic properties of these operations.

The notion of \relsmoothing\ depends on a parameter $\beta:\Z_{\geq 0}\to \Z_{\geq 0}$, which determines the dependence on $\novGrss$ of the radius of the balls over which we average. In order for the notion to behave well we need $\beta$ to grow fast enough. We introduce the notion of an admissible function $\beta$, which ensures this growth.
\begin{notation}
$ $
For
\begin{itemize}
\item an open compact subgroup $K\nsubgrp\nG$, 
    \item $f\in \ncH(\nG)$,
    \item $n\in\Z_{>0}$, $i\in \Z_{\geq 0}$,
    \item $x\in \nG$,
    \item a non-decreasing bounded $\beta:\Z_{\geq 0}\to \Z_{>0}$,
    \item $\xi\in C^{-\infty}(\nG)$,
\end{itemize}
          denote:

    \begin{itemize}
        \item $\mdef[neK]{e_K}$ to be the normalized Haar measure on $K$. 
        \item $\mdef[nlev]{\lev}(f):=\min(\{n\in \Z_{>0}\,|\,f \text{ is bi-}\nGn[G_{-n}]\text{-invariant}\})$. We use the same notation for any function \Rami{or measure} on $\nG$.
        \item   $\mdef[ncSn]{\cS_n}(f):=\neK[e]_{\nGn[G_{-n}]} f \neK[e]_{\nGn[G_{-n}]}$. Note that $\cS_n:\ncH(\nG)\to \ncH(\nG)$ is a linear operator.
        \item $\mdef[ncSxn]{\cS_{x,n}}(f):=\ncSn[\cS_{n}](f 1_{\nGn[G_{-n}]x \nGn[G_{-n}]})+ f 1_{G \smallsetminus (\nGn[G_{-n}]x \nGn[G_{-n}])}$. Note that $\cS_{x,n}:\ncH(\nG)\to \ncH(\nG)$ is a linear operator.
        \item   $\mdef[ncSin]{\cS_{i,n}}(f):=\ncSxn[\cS_{x_1,n}]\circ\cdots \circ\ncSxn[\cS_{x_{k},n}] (f)$, where $x_1, \dots, x_k$ are representatives of the $\nGn[G_{-n}]$-double cosets that intersect \Dima{$\novGrss^{-1}(i)$}. Note that the result does not depend on the representatives or their order. Note also that $\cS_{i,n}:\ncH(\nG)\to \ncH(\nG)$ is a linear operator. 
\item $\mdef[ncSbeta]{\cS_{\beta}}(f):= \ncSin[\cS_{0,\beta(0)}]\circ\cdots \circ \ncSin[\cS_{i_0,\beta(i_0)}] \circ\ncSn[\cS_{\sup(\beta)}](f)$,    where $i_0$ is s.t. $\beta(i_0)=\sup(\beta) $. Note that $\cS_{\beta}(f)$ does not  depend on the choice of $i_0$. Note also that $\cS_{\beta}$ is a linear operator $\ncH(\nG)\to \ncH(\nG)$.
     \item $\ncSn[\cS_{n}](\xi)$ by $$\langle \ncSn[\cS_{n}] (\xi), f\rangle:=\langle  \xi, \ncSn[\cS_{n}] f\rangle .$$   
     \item We define analogously $\ncSxn[\cS_{x,n}](\xi), \ncSin[\cS_{i,n}](\xi), \ncSbeta[\cS_{\beta}](\xi).$ Note that $\ncSn[\cS_n],\ncSxn[\cS_{x,n}],\ncSin[\cS_{i,n}],\ncSbeta[\cS_{\beta}]$ are linear operators $C^{-\infty}(\nG)\to C^{-\infty}(\nG)$. 
    \end{itemize}
    
\end{notation}

\begin{lemma}[\Cref{ssec:app.shell}]\label{lem:shell}
Assume $\ncI(\nGn[G_0])\subset \SL_N(\cO_F)$.
Then there is $\mdef[ncsh]{c_{sh}}\in \Z_{>0}$ s.t.\ for every $x\in \nGrss$ and every
$n\geq \ncsh(\novGrss(x)+1)$ we have $\nGn[G_{-n}]x\nGn[G_{-n}]\subset \nGrss$ and $\novGrss$ is constant
on $\nGn[G_{-n}]x\nGn[G_{-n}]$.
\end{lemma}

\begin{defn}\label{def:adm}
Assume $\ncI(\nGn[G_0])\subset SL_N(\cO_F)$. Call $\beta\in\N[\EitanD{\bfx}]$ $\pi$-\tdef[admissible]{admissible}  if it is non-decreasing on
$\Z_{\geq 0}$ and satisfies, for every $i\in \Z_{\geq 0}$,
$$\beta(i)\geq \max\bigl(\ncsh(i+1),\ \ncreg[c_{reg}(\pi)](i+1)\bigr).$$
Note that there are $\pi$-\admissible\ linear polynomials.
\end{defn}

\begin{notation}\label{not:shell}
For $i\in \Z_{\geq 0}$ denote $\mdef[nSigmai]{\Sigma_i}:=\novGrss^{-1}(i)$.
\end{notation}

\begin{lemma}\label{lem:decomp}
Let $\beta\in\N[\EitanD{\bfx}]$ be non-decreasing with $\beta(i)\geq \ncsh(i+1)$ for every $i\in \Z_{\geq 0}$,
let $j\in \Z_{>0}$ and let $f\in \ncH(\nG)$. Put 
$$i_0:=\min(\{i\in \Z_{\geq 0}\,|\,\beta(i)\geq j\}),
\quad u:=\ncSn[\cS_j](f)\text{ and }W:=G\smallsetminus \bigcup_{i<i_0}\nSigmai.$$ Then:
\begin{enumerate}
    \item\label{lem:decomp:cos} For every $i<i_0$ the set $\nSigmai$ is an open union of
    $\nGn[G_{-\beta(i)}]$-double cosets and is contained in $\nGrss$; the sets $\nSigmai$ with $i<i_0$ and
    the set $W$ are pairwise disjoint and cover $\nG$.
    \item\label{lem:decomp:dec} $\displaystyle \ncSn[\cS_{\min(\beta,j)}](f)=\sum_{i<i_0}\ncSn[\cS_{\beta(i)}](u1_{\nSigmai})+u1_{W}$,
    and $\ncSn[\cS_{\beta(i)}](u1_{\nSigmai})$ is supported in $\nSigmai$.
    \item\label{lem:decomp:inv} $u1_W$ is bi-$\nGn[G_{-j}]$-invariant.
\end{enumerate}
\end{lemma}
\begin{proof}
\eqref{lem:decomp:cos} Let $i<i_0$ and let $x\in \nSigmai$. Then $\beta(i)\geq \ncsh(i+1)=
\ncsh(\novGrss(x)+1)$, so by \Cref{lem:shell} the double coset $\nGn[G_{-\beta(i)}]x\nGn[G_{-\beta(i)}]$ is
contained in $\nGrss$ and $\novGrss$ is constant on it, that is, it is contained in
$\nSigmai$. Thus $\nSigmai$ is a union of $\nGn[G_{-\beta(i)}]$-double cosets, and in particular it is
open. The remaining assertions are clear.

\eqref{lem:decomp:dec} Let $i<i_0$ and let $h\in \ncH(\nG)$. By \eqref{lem:decomp:cos} the
$\nGn[G_{-\beta(i)}]$-double cosets that intersect $\supp(h)\cap \nSigmai$ are exactly the
$\nGn[G_{-\beta(i)}]$-double cosets contained in $\nSigmai$ that intersect $\supp(h)$, and adjoining to
them the ones that do not intersect $\supp(h)$ does not change the result of the corresponding
composition. Hence
\begin{equation}\label{lem:decomp:1}
\ncSin[\cS_{i,\beta(i)}](h)=\ncSn[\cS_{\beta(i)}](h1_{\nSigmai})+h1_{G\smallsetminus \nSigmai},
\end{equation}
and, as $\nSigmai$ is stable under left and right translation by $\nGn[G_{-\beta(i)}]$, the measure
$\ncSn[\cS_{\beta(i)}](h1_{\nSigmai})$ is supported in $\nSigmai$. Since the sets $\nSigmai$ with $i<i_0$
are pairwise disjoint, the operators $\ncSin[\cS_{i,\beta(i)}]$ with $i<i_0$ therefore pairwise commute and
their composition is $h\mapsto \sum_{i<i_0}\ncSn[\cS_{\beta(i)}](h1_{\nSigmai})+h1_{W}$.

By the definition of $i_0$ we have $\min(\beta,j)(i)=j$ for $i\geq i_0$ and
$\min(\beta,j)(i)=\beta(i)$ for $i<i_0$; in particular $\sup(\min(\beta,j))=j$ and $i_0$ is an
admissible choice of the index in the definition of $\ncSn[\cS_{\min(\beta,j)}]$. Thus
$$\ncSn[\cS_{\min(\beta,j)}](f)=\ncSin[\cS_{0,\beta(0)}]\circ\cdots\circ\ncSin[\cS_{i_0-1,\beta(i_0-1)}]\circ\ncSin[\cS_{i_0,j}](u).$$
The measure $u=\ncSn[\cS_j](f)$ is bi-$\nGn[G_{-j}]$-invariant, hence so is $u1_D$ for every $\nGn[G_{-j}]$-double
coset $D$, and therefore $\ncSxn[\cS_{x,j}](u)=u$ for every $x\in \nG$ and $\ncSin[\cS_{i_0,j}](u)=u$. The assertion
now follows from the previous paragraph.

\eqref{lem:decomp:inv} Let $i<i_0$. Then $\beta(i)<j$, so $\nGn[G_{-j}]\subset \nGn[G_{-\beta(i)}]$ and every
$\nGn[G_{-\beta(i)}]$-double coset is a union of $\nGn[G_{-j}]$-double cosets. By \eqref{lem:decomp:cos} the
set $\nSigmai$ is therefore a union of $\nGn[G_{-j}]$-double cosets, and hence so is $W$. Since $u$ is
bi-$\nGn[G_{-j}]$-invariant, so is $u1_W$.
\end{proof}

\begin{lemma}\label{lem:contract}
For every $t\in[1,\infty]$, every $n\in\Z_{>0}$
the operators $\ncSn[\cS_n], \ncSxn[\cS_{x,n}]$, $\ncSin[\cS_{i,n}]$ and $\ncSbeta[\cS_{\beta}]$  on $L^t(\nG,\nmuG)$ are \Dima{non-expansive} and map non-negative functions to non-negative functions.
\end{lemma}
\begin{proof}
    We identify a measure on $\nG$ with its density with respect to $\nmuG$. The group $\nG$ is
    unimodular, so left and right translations are isometries of $L^t(\nG,\nmuG)$, and
    \begin{equation}\label{lem:contract:1}
    (\ncSn[\cS_n](f))(g)=\int_{k_1\in \nGn[G_{-n}]}\int_{k_2\in \nGn[G_{-n}]}f(k_1^{-1}gk_2^{-1})\,\neK[e]_{\nGn[G_{-n}]}(k_1)\neK[e]_{\nGn[G_{-n}]}(k_2)
    \end{equation}
    exhibits $\ncSn[\cS_n](f)$ as an average of translates of $f$ with respect to a probability measure.
    For $t<\infty$ Minkowski's integral inequality applied to \eqref{lem:contract:1} gives
    $\|\ncSn[\cS_n](f)\|_{L^t}\leq \|f\|_{L^t}$, and for $t=\infty$ the same bound is immediate.

    Denote $D:=\nGn[G_{-n}]x\nGn[G_{-n}]$. The set $D$ is stable under left and right translation by $\nGn[G_{-n}]$,
    so by \eqref{lem:contract:1} the measure $\ncSn[\cS_n](f1_D)$ is supported in $D$. Hence the two
    summands of $\ncSxn[\cS_{x,n}](f)=\ncSn[\cS_n](f 1_D)+f 1_{G\smallsetminus D}$ have disjoint supports, and for
    $t<\infty$
    $$\|\ncSxn[\cS_{x,n}](f)\|_{L^t}^t=\|\ncSn[\cS_n](f 1_D)\|_{L^t}^t+\|f 1_{G\smallsetminus D}\|_{L^t}^t
    \leq \|f 1_D\|_{L^t}^t+\|f 1_{G\smallsetminus D}\|_{L^t}^t=\|f\|_{L^t}^t,$$
    and for $t=\infty$ the same with the maximum in place of the sum. Thus $\ncSxn[\cS_{x,n}]$ is \Dima{a non-expansive operator on} $L^t(\nG,\nmuG)$, and so are $\ncSin[\cS_{i,n}]$ and $\ncSbeta[\cS_{\beta}]$, being compositions of
    finitely many operators of this form.

    Finally $\neK[e]_{\nGn[G_{-n}]}$ is a non-negative measure, so by \eqref{lem:contract:1} all four operators
    map non-negative functions to non-negative functions.
\end{proof}

\subsection{Effective Kazhdan--Yom-Din formula and effective Harish-Chandra smoothness for smoothing}\label{ssec:KY.S}
In this subsection we reformulate the tools discussed above in the language of \relsmoothing.

Our version of the Kazhdan--Yom-Din formula becomes \Cref{cor:KY.S.min} and our version of Harish-Chandra's smoothness becomes \Cref{cor:lim.S}. These are the two main ingredients of the proof of \Cref{thm:B}.

\Cref{thm:KY} implies the following:
\begin{cor}\label{cor:KY.S}
Let $\pi$ be an irreducible tempered representation of $\nG$. Let $m$ be a matrix coefficient of $\pi$ with $m(1)\neq 0$. Then there exist $c\in \Z_{>0}$ and 
 $\alpha_1,\dots,\alpha_k\in \C$ s.t. for every $n\in \Z_{>0}$ we have
$$\ncSn[\cS_n](\nchipi)=\ncSn[\cS_n]\Big(\sum_{i=1}^k \alpha_{i}\ncAn[\cA_{cn+i}](m)\Big).$$    
\end{cor}
\begin{proof}
    Write $m=\nmvw$ and put $n_0$ to be the level of $m$. Since $m$ is bi-$\nGn[G_{-n_0}]$-invariant we have
    $m_{\neK[e]_{\nGn[G_{-n_0}]}v,\,\neK[e]_{\nGn[G_{-n_0}]}w}=m$, so we may and do assume $v\in \pi^{\nGn[G_{-n_0}]}$ and
    $w\in \ntildepi^{\nGn[G_{-n_0}]}$; note that $\langle v,w\rangle=m(1)\neq 0$.

    Let $r,\alpha^{KY}_1,\dots,\alpha^{KY}_r$ and $\nccA[c_\cA]$ be as in \Cref{thm:KY}. Put
    $$k:=r,\qquad \alpha_i:=\frac{\alpha^{KY}_i}{\langle v,w\rangle},\qquad c:=\nccA[c_\cA] n_0+1,
    \qquad \Phi_n:=\sum_{i=1}^k \alpha_{i}\ncAn[\cA_{cn+i}](m).$$

    Fix $n\in \Z_{>0}$ and put $n':=\max(n,n_0)$. As $n,n_0\geq 1$ we have $n'\leq n n_0$, so
    \begin{equation}\label{cor:KY.S:1}
    cn=c_\cA n_0 n+n>c_\cA n' .
    \end{equation}
    Moreover $\nGn[G_{-n'}]\subset \nGn[G_{-n_0}]$ and $\nGn[G_{-n'}]\subset \nGn[G_{-n}]$, so
    $v\in \pi^{\nGn[G_{-n'}]}$, $w\in \ntildepi^{\nGn[G_{-n'}]}$, and $\ncSn[\cS_n](f)\in \ncH_{\nGn[G_{-n}]}(\nG)\subset
    \ncH_{\nGn[G_{-n'}]}(\nG)$ for every $f\in \ncH(\nG)$. Hence \Cref{thm:KY}, applied with $n'$ in place of
    $n$, with $\ncSn[\cS_n](f)$ in place of $f$ and with $cn$ in place of $k$, which is legitimate by
    \eqref{cor:KY.S:1}, gives
    $$\langle \nchipi,\ncSn[\cS_n](f)\rangle=\langle \Phi_n,\ncSn[\cS_n](f)\rangle .$$
    By the definition of $\ncSn[\cS_n]$ on $C^{-\infty}(\nG)$ this reads
    $\langle \ncSn[\cS_n](\nchipi),f\rangle=\langle \ncSn[\cS_n](\Phi_n),f\rangle$ for every $f\in \ncH(\nG)$.
\end{proof}
\begin{cor}\label{cor:KY.S.min}
Let $\pi$ and $m$ be as in \Cref{cor:KY.S}, and let $c$ and $\alpha_1,\dots,\alpha_k$ be as there. Then for any $\pi$-\admissible\ $\beta$ and any $j\in \Z_{>0}$ we have
$$\ncSn[\cS_{\min(\beta,j)}](\nchipi)=\ncSn[\cS_{\min(\beta,j)}]\Big(\sum_{i=1}^k \alpha_{i}\ncAn[\cA_{c\min(\beta,j)+i}](m)\Big).$$ 
\end{cor}
\begin{proof}
    For $n\in \Z_{>0}$ denote $\Phi_n:=\sum_{i=1}^k \alpha_{i}\ncAn[\cA_{cn+i}](m)$, and denote
    $\Phi:=\sum_{i=1}^k \alpha_{i}\ncAn[\cA_{c\min(\beta,j)+i}](m)$. Let $i_0$, $u$ and $W$ be as in
    \Cref{lem:decomp}. By the definition of $\ncAn[\cA_\gamma]$,
    \begin{equation}\label{cor:KY.S.min:1}
    \Phi|_{\nSigmai}=\Phi_{\beta(i)}|_{\nSigmai}\quad (i<i_0),
    \qquad \Phi|_{W\cap \nGrss}=\Phi_{j}|_{W\cap \nGrss} ,
    \end{equation}
    the second equality because $\novGrss(y)\geq i_0$ and hence $\min(\beta,j)(\novGrss(y))=j$
    for every $y\in W\cap \nGrss$.

    Let $f\in \ncH(\nG)$. By \Cref{cor:KY.S} we have, for every $n\in \Z_{>0}$ and every
    $h\in \ncH(\nG)$,
    \begin{equation}\label{cor:KY.S.min:2}
    \langle \nchipi,\ncSn[\cS_n](h)\rangle=\langle \ncSn[\cS_n](\nchipi),h\rangle
    =\langle \ncSn[\cS_n](\Phi_n),h\rangle=\langle \Phi_n,\ncSn[\cS_n](h)\rangle .
    \end{equation}
    Applying this with $n=\beta(i)$ and $h=u1_{\nSigmai}$ for $i<i_0$, and with $n=j$ and
    $h=u1_W$ --- legitimate for the latter since $\ncSn[\cS_j](u1_W)=u1_W$ by
    \Cref{lem:decomp}\eqref{lem:decomp:inv} --- and using
    \Cref{lem:decomp}\eqref{lem:decomp:dec} together with \eqref{cor:KY.S.min:1}, we get
    \begin{align*}
    \langle \ncSn[\cS_{\min(\beta,j)}](\nchipi),f\rangle
    &=\langle \nchipi,\ncSn[\cS_{\min(\beta,j)}](f)\rangle
    =\sum_{i<i_0}\langle \nchipi,\ncSn[\cS_{\beta(i)}](u1_{\nSigmai})\rangle+\langle \nchipi,u1_W\rangle\\
    &\overset{\eqref{cor:KY.S.min:2}}{=}
    \sum_{i<i_0}\langle \Phi_{\beta(i)},\ncSn[\cS_{\beta(i)}](u1_{\nSigmai})\rangle+\langle \Phi_j,u1_W\rangle\\
    &\overset{\eqref{cor:KY.S.min:1}}{=}
    \sum_{i<i_0}\langle \Phi,\ncSn[\cS_{\beta(i)}](u1_{\nSigmai})\rangle+\langle \Phi,u1_W\rangle
    =\langle \Phi,\ncSn[\cS_{\min(\beta,j)}](f)\rangle,
    \end{align*}
    where the passage to \eqref{cor:KY.S.min:1} uses that $\ncSn[\cS_{\beta(i)}](u1_{\nSigmai})$ is
    supported in $\nSigmai$ and that $u1_W$ is supported in $W$. The right hand side equals
    $\langle \ncSn[\cS_{\min(\beta,j)}](\Phi),f\rangle$.
\end{proof}
\Cref{thm:eff.sm} gives us:
\begin{cor}\label{cor:lim.S}
Assume $\ncI(\nGn[G_0])\subset SL_N(\cO_F)$. Let $\pi$ be as in \Cref{cor:KY.S}. Then for any $\pi$-\admissible\ linear $\beta\in \N[\EitanD{\bfx}]$ we have: 
    $$\lim_{j\to \infty} \ncSn[\cS_{\min(\beta,j)}](\nchipi)=\nchipi .$$
\end{cor}
\begin{proof}
    Let $f\in \ncH(\nG)$ and let $j\geq \nlev(f)$. Then $\nGn[G_{-j}]\subset \nGn[G_{-\lev(f)}]$, so $f$ is
    bi-$\nGn[G_{-j}]$-invariant and $\ncSn[\cS_j](f)=f$. Let $i_0$ and $W$ be as in \Cref{lem:decomp}.

    Fix $i<i_0$ and let $y\in \nSigmai$. By \Cref{lem:decomp}\eqref{lem:decomp:cos} we have
    $y\in \nGrss$, and $\novGrss(y)=i$ and $\beta(i)\geq \ncreg[c_{reg}(\pi)](i+1)$, so
    \Cref{thm:eff.sm} gives that $\nchipi$ is a function on $\nSigmai$ and is constant on
    $y\nGn[G_{-\beta(i)}]$. The character is
    invariant under conjugation, so for $k\in \nGn[G_{-\beta(i)}]$ we get
    $\nchipi(ky)=\nchipi(yk)=\nchipi(y)$. Thus $\nchipi|_{\nSigmai}$ is
    bi-$\nGn[G_{-\beta(i)}]$-invariant.

    Let $h\in \ncH(\nG)$ be supported in $\nSigmai$. Then $\ncSn[\cS_{\beta(i)}](h)$ is supported in
    $\nSigmai$ as well, and 
    \begin{equation}\label{cor:lim.S:1}
    \langle \nchipi,\ncSn[\cS_{\beta(i)}](h)\rangle=\langle \ncSn[\cS_{\beta(i)}](\nchipi|_{\nSigmai}),h\rangle
    =\langle \nchipi,h\rangle ,
    \end{equation}
    By \Cref{lem:decomp}\eqref{lem:decomp:dec} and \eqref{cor:lim.S:1},
    \begin{align*}
    \langle \ncSn[\cS_{\min(\beta,j)}](\nchipi),f\rangle
    &=\langle \nchipi,\ncSn[\cS_{\min(\beta,j)}](f)\rangle
    =\sum_{i<i_0}\langle \nchipi,\ncSn[\cS_{\beta(i)}](f1_{\nSigmai})\rangle+\langle \nchipi,f1_W\rangle\\
    &\overset{\eqref{cor:lim.S:1}}{=}
    \sum_{i<i_0}\langle \nchipi,f1_{\nSigmai}\rangle+\langle \nchipi,f1_W\rangle
    =\langle \nchipi,f\rangle .
    \end{align*}
    Since this holds for every $f\in \ncH(\nG)$ and every $j\geq \nlev(f)$, the assertion follows.
\end{proof}
\subsection{Proof of \Cref{thm:B}}\label{ssec:pf.B}
\Dima{The following lemma is evident.}
\begin{lemma}\label{lem:A.mon}
Let $f\in C^\infty(\nG)$ be non-negative and let $n\leq n'$.  Then $\ncAn[\cA_n](f)\leq \ncAn[\cA_{n'}](f)$.
\end{lemma}
\Rami{The next lemma follows immediately from \Cref{lem:we.eq}.}
\begin{lemma}\label{lem:transfer}
\RamiC{There is}
$c_0\in \Z_{>0}$ s.t.\ for every non-negative $f\in C^\infty(\nG)$ and every
$\alpha:\Z_{\geq 0}\to\Z_{\RamiA{>} 0}$ we have
$$\ncAalpha(f)\leq \ncAzeroalpha[\cA^0_{c_0\alpha}](f).$$
\end{lemma}

\RamiE{
We will \EitanD{prove} the following equivalent formulation of \Cref{thm:B}:
\begin{theorem}\label{thm:B.bud}
        Let $\pi$ be an irreducible tempered representation of $\nG$.  Let $m$ be a matrix coefficient of $\pi$ with $m(1)\neq 0$. Then there is a linear function  $\beta \in \N[\EitanD{\bfx}]$  s.t.  
        for any $t\in (1,\infty)$ if $$\ncAzeroalpha[\cA^0_\beta](|m|)\in L^t_{loc}(\nG)$$
        then 
        $$\chi_\pi\in L^{t}_{loc}(\nG).$$
\end{theorem}
}

\begin{proof}
Without loss of generality \Rami{we may assume that} $\ncI$ satisfies $\ncI(\nGn[G_0])\subset SL_N(\cO_F)$. 

Let $c$ and $\alpha_1,\dots,\alpha_k$ be as in \Cref{cor:KY.S}, let $c_0$ be as in
\Cref{lem:transfer}, and let $\beta_1\in \N[\EitanD{\bfx}]$ be a $\pi$-\admissible\ linear polynomial. Put
$$\gamma:=c\beta_1+k,\qquad \beta:=c_0\gamma.$$
The polynomial $\beta$ is linear. Let $t\in (1,\infty)$ and assume $\ncAzeroalpha[\cA^0_\beta](|m|)\in L^t_{loc}(\nG)$. We need to show that $\chi_\pi\in L^t_{loc}(G)$.

Let $$\Psi:=\Bigl(\sum_{i=1}^k|\alpha_i|\Bigr)\ncAn[\cA_{\gamma}](|m|)$$
By \Cref{lem:transfer},
\begin{equation}\label{thm:B:1}
\Psi\leq \Bigl(\sum_{i=1}^k|\alpha_i|\Bigr)\ncAzeroalpha[\cA^0_{\beta}](|m|),
\end{equation}
so $\Psi\in L^t_{loc}(\nG)$.

Fix a compact open subset $X\subset \nG$ and denote  $$X^\sharp\Rami{:=\nGn[G_{-\beta_1(0)}] X \nGn[G_{-\beta_1(0)}]}$$
\Rami{From \eqref{thm:B:1} we obtain:}
$$C:=\|\Psi 1_{X^\sharp}\|_{L^t}<\infty .$$

Let $j\geq \beta_1(0)$ and put $\Phi_j:=\sum_{i=1}^k\alpha_i\ncAn[\cA_{c\min(\beta_1,j)+i}](m)$. For every
$x\in \nGrss$ and every $1\leq i\leq k$ we have $c\min(\beta_1,j)(\novGrss(x))+i\leq
\gamma(\novGrss(x))$, so by \Cref{lem:A.mon}
\begin{equation}\label{thm:B:2}
|\Phi_j|\leq \sum_{i=1}^k|\alpha_i|\,\ncAn[\cA_{c\min(\beta_1,j)+i}](|m|)\leq \Psi .
\end{equation}
\Rami{
Thus:
\begin{equation}\label{eq:S.chi.X}
\begin{split}
1_{X^\sharp}\ncSn[\cS_{\min(\beta_1,j)}](\nchipi)
&\overset{\text{Cor \ref{cor:KY.S.min}}}{=}
1_{X^\sharp}\ncSn[\cS_{\min(\beta_1,j)}]\Big(\sum_{i=1}^k \alpha_{i}\ncAn[\cA_{c\min(\beta_1,j)+i}](m)\Big)\\
&=1_{X^\sharp}\ncSn[\cS_{\min(\beta_1,j)}](\Phi_j)
=\ncSn[\cS_{\min(\beta_1,j)}](1_{X^\sharp}\Phi_j).
\end{split}
\end{equation}
Hence
\begin{equation}\label{eq:bnd.S.chi}
\begin{split}
\|1_{X^\sharp}\ncSn[\cS_{\min(\beta_1,j)}](\nchipi)\|_{L^t}
&\overset{\eqref{eq:S.chi.X}}{=}\|\ncSn[\cS_{\min(\beta_1,j)}](1_{X^\sharp}\Phi_j)\|_{L^t}\\
&\overset{\text{Lem \ref{lem:contract}}}{\leq}\|1_{X^\sharp}\Phi_j\|_{L^t}
\overset{\eqref{thm:B:2}}{\leq}\|1_{X^\sharp}\Psi\|_{L^t}=C.
\end{split}
\end{equation}
By \Cref{cor:lim.S} we have $$\lim_{j\to \infty}\ncSn[\cS_{\min(\beta_1,j)}](\nchipi)=\nchipi$$ in
$C^{-\infty}(\nG)$.
Thus
$$\lim_{j\to \infty}1_{X^\sharp}\ncSn[\cS_{\min(\beta_1,j)}](\nchipi)=1_{X^\sharp}\nchipi.$$
By \Cref{prop:Lt}, this together with \eqref{eq:bnd.S.chi} implies that 
$$1_{X^\sharp}\nchipi\in L^t(X)$$
This implies the assertion.
}
\end{proof}
\section{Proof of \Cref{thm:C}}\label{sec:pf.C}
\begin{proof}[Idea of the proof of \Cref{thm:C}]
    Both $\ncAzeron[\cA^0_k](f)(x)$ and $\nOmegazeron[\Omega^0_k](f)(x)$ are integrals of $f$ over a ball in $\ndotaction[G\cdot x]$ with respect to two different measures. Denote the ratio of these measures by $\rho_{k,x}$.
    
    Our aim is to bound $\rho_{k,x}$. We show that we can bound it in terms of $\nmuGx\bigl(\nGx\cap \nGzeron[G^0_{k}]\bigr)$. We bound the latter in \Cref{lem:vol.tor} by counting \GenRed{$\nzeroT[^0G_x]$}-cosets.
\end{proof}
\subsection{The function $\rho_{k,x}$}\label{ssec:rho}
In this subsection we introduce the function $\rho_{k,x}$, which bridges between \RamiC{$\Omega^0$ and $\cA^0$}.
\begin{notation}\label{not:phix}
For $x\in \nGrss$ denote by $\mdef[nGadx]{G^{ad}_x}$ the image of the centralizer $\nGx$ in $\nGad$, and
denote by $\mdef[nphix]{\phi_x}:\nGad\to \ndotaction[G\cdot x]$ the map $\phi_x([g]):=[g]\cdot x$.
\end{notation}

\begin{notation}\label{not:muZ}
Denote by $\mdef[nmucZ]{\mu_{\cZ(G)}}$ the Haar measure on $\ncZ(\nG)$ that corresponds to $\nmuG$ and
$\nmuGad$, and for $x\in \nGrss$ denote by $\mdef[nnux]{\nu_x}$ the Haar measure on $\nGadx$ that
corresponds to $\nmuGx$ and $\nmucZ$.
\end{notation}
\Dima{The following lemma follows from the definitions.}
\begin{lemma}\label{lem:push}
Let $x\in \nGrss$. Then $\nphix$ induces a bijection $\nGad/\nGadx\to \ndotaction[G\cdot x]$, and for every
$e\in C_c(\nGad)$
$$\int_{\nGad}e\,\nmuGad=\int_{\ndotaction[G\cdot x]}\Bigl(\int_{\nGadx}e([g]h)\,\nnux(h)\Bigr)\,\nmuGorb([g]\cdot x).$$
\end{lemma}
\begin{notation}\label{not:rho}
For $x\in \nGrss$ and $k\in \Z_{\geq 0}$ denote
$$\mdef[nrhokx]{\rho_{k,x}}:\ndotaction[G\cdot x]\to \R_{\geq 0},\qquad
\nrhokx[\rho_{k,x}]([g]\cdot x):=\nnux\bigl(\{h\in \nGadx\,|\,[g]h\in \nGadzeron[(G^{ad})^0_k]\}\bigr).$$
This is well defined: if $[g_1]\cdot x=[g_2]\cdot x$ then $[g_2]=[g_1]h_0$ for some $h_0\in \nGadx$, and
$h\mapsto h_0h$ preserves $\nnux$.
\end{notation}
The following lemma is obvious.
\begin{lemma}\label{lem:rho.supp}
Let $x\in \nGrss$ and $k\in \Z_{\geq 0}$. Then $\supp(\nrhokx[\rho_{k,x}])\subset \nGzeron[G^0_k]\cdot x$.
\end{lemma}
\Cref{lem:push} gives:
\begin{cor}\label{cor:A.rho}
Let $x\in \nGrss$, let $k\in \Z_{\geq 0}$ and let $f\in C^\infty(\nG)$. Then
$$\ncAzeron[\cA^0_k](f)(x)=\int_{\ndotaction[G\cdot x]}f\,\nrhokx[\rho_{k,x}]\,\nmuGorb.$$
\end{cor}
\begin{proof}
    It follows from \Cref{lem:push} applied to $e:=1_{\nGadzeron[(G^{ad})^0_k]}\cdot (f\circ \nphix)$.
\end{proof}

\subsection{Bound on $\rho_{k,x}$}\label{ssec:rho.bnd}
In this subsection we give a polynomial bound on $\nrhokx[\rho_{k,x}]$ in terms of $k$.
{\begin{lemma}[{cf. \cite[Chapter II, Proposition 6.3]
{Neu}}]\label{lem:roots}
    Let $P(z)=z^n+a_{n-1}z^{n-1}+\dots+a_0\in F[z]$ and let $\lam\in \nbarF$ be a root of $P$. Then
    $$\nval(\lam)\geq \mdef[nmP]{m_P}:=\min_{0\leq j<n}\frac{\nval(a_j)}{n-j}.$$
\end{lemma}
\begin{cor}\label{cor:roots}
    Let $P$ and $\lam$ be as in \Cref{lem:roots} and assume in addition that $\nval(a_0)=0$. Then
    $$\nmP\leq \nval(\lam)\leq -(n-1)\nmP.$$
\end{cor}

\begin{cor}\label{cor:eig}
    Assume that $\nbfG=SL_{N,\nF}$ and $\ncI=Id$. Then for every $y\in \nG$ and every eigenvalue
    $\lam\in \nbarF$ of $y$ we have
    $$-\novzeroG(y)\leq \nval(\lam)\leq (\nN-1)\novzeroG(y).$$
\end{cor}
\begin{proof}
    Write the characteristic polynomial of $y$ as $P(z)=z^N+a_{N-1}z^{N-1}+\dots+a_0$. Up to sign
    $a_j$ is the sum of the principal minors of $y$ of size $\nN-j$, so
    $\nval(a_j)\geq -(\nN-j)\novzeroG(y)$ and thus $\nmP\geq -\novzeroG(y)$. Moreover
    $a_0=\pm\det(y)=\pm1$. Now apply \Cref{cor:roots}.
\end{proof}}

\begin{lemma}\label{lem:vol.tor}
There is ${\beta_0}\in\N[\EitanD{\bfx}]$ s.t. for every torus $\bfT\nsubgrp\nbfG$ defined over $\nF$ and every
$k\in \Z_{\geq 0}$
$$\mu_{T}\bigl(T\cap \nGzeron[G^0_{k}]\bigr)\leq \beta_0(k),$$
where $\mu_T$ is the Haar measure on $T:=\bfT(\nF)$ normalized by $\mu_T(\nzeroT)=1$.
\end{lemma}
\begin{proof}[Idea of the proof]
We construct a homomorphism $\theta$ from $T$ to a lattice whose kernel is $\nzeroT$. The construction is based on the valuations of the eigenvalues of the elements of $T$. Thus, by \Cref{cor:eig}, the diameter of $\theta(\RamiC{\nGzeron[G^0_k]}\cap T)$ is bounded linearly in $k$. This bounds the number of $\nzeroT$-cosets that intersect $\RamiC{\nGzeron[G^0_k]}\cap T$, and gives the required bound on the measure.
\end{proof}

\begin{proof}
{
We may assume without loss of generality that
$\nbfG=SL_{N,\nF}$ and $\ncI=Id$.
Take $\beta_0(\EitanD{\bfx}):=(2\cdot \nN!\cdot (\nN-1)\EitanD{\bfx}+1)^N$.
\begin{enumerate}[{Step} 1.]
\item The eigenvalue homomorphism.\\
We will construct a homomorphism from $T$ to a lattice whose kernel is $\nzeroT$.
The torus $\bfT$ splits over $\nFsep$, so $T$ acts on $(\nFsep)^N$ by a direct sum of characters
$\chi_1,\dots,\chi_N$ of $\bfT_{\Rami{F^{sep}}}$. For $y\in T$ each $\chi_j(y)$ is a root of the characteristic
polynomial of $y$, which is monic of degree $\nN$ over $\nF$, so $\chi_j(y)$ lies in an extension of
$\nF$ of degree at most $\nN$ and therefore $\nval(\chi_j(y))\in (\nN!)^{-1}\Z$. Thus
$$\theta:T\to (\nN!)^{-1}\Z^N,\qquad \theta(y):=(\nval(\chi_1(y)),\dots,\nval(\chi_N(y)))$$
is a homomorphism. Fixing a basis of $(\nFsep)^N$ in which $T$ acts diagonally, $y\in \ker\theta$
if and only if $y$ has bounded powers, that is, if and only if $y$ lies in a compact subgroup of
$T$. Hence $\ker\theta={}\nzeroT$ by \Cref{lem:tor}\eqref{lem:tor:T0}.

\item The bound on $\mu_{T}\bigl(T\cap \nGzeron[G^0_{k}]\bigr)$.\\
By \Cref{cor:eig} we have $\|\theta(y)\|_\infty\leq (\nN-1)\novzeroG(y)$ for every $y\in T$. The set
$T\cap \nGzeron[G^0_k]$ is covered by the cosets of $\nzeroT$ that it intersects, and by Step 1 the map $\theta$
induces an injection of $T/{}\nzeroT$ into $(\nN!)^{-1}\Z^N$, so
$$\mu_T(T\cap \nGzeron[G^0_k])\leq \#\bigl\{C\in T/{}\nzeroT\,\big|\, C\cap \nGzeron[G^0_{k}]\neq \emptyset\bigr\}
\leq \bigl(2\cdot \nN!\cdot (\nN-1)k+1\bigr)^N=\beta_0(k).$$
\end{enumerate}}
\end{proof}
\Rami{
\begin{remark}
    Note that this lemma is a bit surprising, since the collection of tori in $\bfG$ is not  compact, so it is not clear that even fro a fixed $k$ the l.h.s. will be bounded.

    We also note that  a much weaker bound on the l.h.s. that depends (logarithmically) on the parameter of the torus would be sufficient for our purposes. 
\end{remark}
}

\GenRed{
\begin{cor}\label{lem:vol}
Let $\beta_0$ be as in \Cref{lem:vol.tor}. Then for every $x\in \nGrss$ and every $k\in \Z_{\geq 0}$
$$\nmuGx\bigl(\nGx\cap \nGzeron[G^0_{k}]\bigr)\leq \beta_0(k).$$
\end{cor}
\begin{proof}
It follows immediately from 
 \Cref{lem:tor}\eqref{lem:tor:cent}, and the previous lemma.
\end{proof}
}
\RamiA{
\begin{cor}\label{lem:vol.ad}
    There is $\beta_0''\in\N[\EitanD{\bfx}]$ s.t. for every $x\in \nGrss$ and every $k\in \Z_{\geq 0}$
$$\nnux\bigl(\nGadx\cap \nGadzeron[(G^{ad})^0_k]\bigr)\leq \beta_0''(k).$$
\end{cor}
\begin{proof}
Put $z_0:=\nmucZ(\ncZ(\nG)\cap \nGn[G_0])\in \R_{>0}$ and
    $$c_3:=\max(\{\novzeroG(z)\,|\,z\in \ncZ(\nG)\cap \nGn[G_0]\}),$$ which is finite since $\ncZ(\nG)\cap \nGn[G_0]$ is
    compact and $\novzeroG$ is locally constant.
{Take $$\beta_0''(\EitanD{\bfx}):=\lceil z_0^{-1}\rceil\,\GenRed{\beta_0}(\EitanD{\bfx}+c_3),$$ where \GenRed{$\beta_0$ is the polynomial given by \Cref{lem:vol.tor}}}.

Let $q:\nG\to \nGad$ be the natural map.
Note that 
$$q(\nGx\cap \nGzeron[G^0_{k}])=\nGadx\cap \nGadzeron[(G^{ad})^0_{k}].$$
Thus, for any $g\in \nGadx\cap \nGadzeron[(G^{ad})^0_{k}]$ the set $q^{-1}(g) \cap (\nGx\cap \nGzeron[G^0_{k+c_3}])$ includes a coset of $\ncZ(\nG)\cap \nGn[G_0]$.

For any $g\in \nGad$ let $\mu_{q^{-1}(g)}$ be the measure on $q^{-1}(g)$ coming from its identification with 
$\ncZ(\nG)$.
We have
$$\mu_{q^{-1}(g)}\bigl(q^{-1}(g) \cap (\nGx\cap \nGzeron[G^0_{k+c_3}])\bigr)\geq z_0 .$$

We get
    $$\nmuGx\bigl(\nGx\cap \nGzeron[G^0_{k+c_3}]\bigr)\geq \int_{\nGadx\cap \nGadzeron[(G^{ad})^0_{k}]}
    \mu_{q^{-1}(g)}\bigl(q^{-1}(g) \cap (\nGx\cap \nGzeron[G^0_{k+c_3}])\bigr)\nnux(g)\geq z_0\,\nnux(\nGadx\cap \nGadzeron[(G^{ad})^0_{k}]).$$

Thus
$$\nu_x(\nGadx\cap \nGadzeron[(G^{ad})^0_{k}])\leq 
z_0^{-1}\nmuGx\bigl(\nGx\cap \nGzeron[G^0_{k+c_3}]\bigr)\overset{\text{Cor \ref{lem:vol}}}{\leq}
\frac{1}{z_0}\,\GenRed{\beta_0}(k+c_3){\leq\beta_0''(k),}$$
{as required}.
\end{proof}
}
\begin{lemma}\label{lem:push.bnd}
There is $\beta_1\in\N[\EitanD{\bfx}]$ s.t. for every $x\in \nGrss$ and every $k\in \Z_{\geq 0}$
$$\nrhokx[\rho_{k,x}]\leq \beta_1(k).$$
\end{lemma}
\begin{proof}
     
\Rami{Take $\beta_1(\EitanD{\bfx}):=\beta_0''(N\EitanD{\bfx})$ where $\beta_0''$ is the polynomial given by \Cref{lem:vol.ad}.}

    Let $x\in \nGrss$ and $k\in \Z_{\geq 0}$, and let $[g]\in \nGad$ be such that
    $\nrhokx[\rho_{k,x}]([g]\cdot x)\neq 0$. Choose $h_0\in \nGadx$ with $[g]h_0\in \nGadzeron[(G^{ad})^0_k]$; since
    $\nnux$ is invariant,
    $$\nrhokx[\rho_{k,x}]([g]\cdot x)=\nnux\bigl(\{h\in \nGadx\,|\,[g]h_0h\in \nGadzeron[(G^{ad})^0_k]\}\bigr)
    \leq \nnux\bigl(\nGadx\cap ([g]h_0)^{-1}\nGadzeron[(G^{ad})^0_k]\bigr).$$
    Write $[g]h_0=[g']$ with $g'\in \nGzeron[G^0_k]$. \GenRed{As $\det(\ncI(g'))=1$, every entry of $\ncI(g')^{-1}$ is a minor of $\ncI(g')$ of size $\nN-1$, so}
    $\novzeroG(g'^{-1})\leq (\nN-1)k$, so $g'^{-1}\nGzeron[G^0_k]\subset \nGzeron[G^0_{Nk}]$ and therefore
\Rami{$$
    \nrhokx[\rho_{k,x}]([g]\cdot x)\leq \nnux\bigl(\nGadx\cap \nGadzeron[(G^{ad})^0_{Nk}]\bigr)\overset{\text{Cor \ref{lem:vol.ad}}}{\leq} \beta_0''(Nk)=\beta_1(k),
    $$
as required}.
\end{proof}
\subsection{Proof of \Cref{thm:C}}\label{ssec:pf.C}
\RamiE{
We will \EitanD{prove} the following stronger version of \Cref{thm:C}:
\begin{theorem}\label{thm:C.bud}
Let $f\in C^\infty(\nG)$ be a non-negative function.
 Then for any $\alpha \in \N[\EitanD{\bfx}]$ there is 
$\beta\in\N[\EitanD{\bfx}]$
s.t. 
  $$\ncAzeroalpha[\cA^0_\alpha](f)\leq (\beta\circ \novGrss)\cdot \nOmegazeroalpha[\Omega^0_\alpha](f). $$
\end{theorem}

}
\begin{proof}
    Let $\alpha\in \N[\EitanD{\bfx}]$, let $\beta_1$ be as in \Cref{lem:push.bnd} and put
    $\beta:=\beta_1\circ \alpha$. Let $f\in C^\infty(\nG)$ be non-negative, let $x\in \nGrss$ and
    put $k:=\alpha(\novGrss(x))$. Then
    \begin{align*}
    \ncAzeroalpha[\cA^0_\alpha](f)(x)=\ncAzeron[\cA^0_k](f)(x)
    &\overset{\text{Cor \ref{cor:A.rho}}}{=}\int_{\ndotaction[G\cdot x]}f\,\nrhokx[\rho_{k,x}]\,\nmuGorb\\
    &\overset{\text{Lem \ref{lem:rho.supp}}}{=}\int_{\nGzeron[G^0_k]\cdot x}f\,\nrhokx[\rho_{k,x}]\,\nmuGorb\\
    &\overset{\text{Lem \ref{lem:push.bnd}}}{\leq}
    \beta_1(k)\int_{\nGzeron[G^0_k]\cdot x}f\,\nmuGorb\\
    &=\beta(\novGrss(x))\,\nOmegazeroalpha[\Omega^0_\alpha](f)(x).
    \end{align*}
\end{proof}

\section{Proof of \Cref{thm:A}}\label{sec:pf.A}
\begin{notation}
For a measure space $(Z,\mu)$ denote
$$\mdef[nLinftyloc]{L^{<\infty}_{loc}}(Z,\mu):=\bigcap_{s<\infty}L^s_{loc}(Z,\mu).$$
\end{notation}

\begin{lemma}\label{lem:ov.Lt}
For every $\beta\in\N[\EitanD{\bfx}]$ we have $\beta\circ \novGrss\in \nLinftyloc(\nG,\nmuG)$.
\end{lemma}
\begin{proof}
    Let $X\subset \nG$ be a compact open subset and let $s\in(1,\infty)$. The function $\novzeroG$ is
    bounded on $X$, so it is enough to show that $\max(0,\nval(\nDelta))^d\in L^s(X,\nmuG)$ for every
    $d\in \Z_{>0}$. By \cite[Theorem 1.3]{GH_lct_pos} there is $\eps\in \R_{>0}$ with
    $|\nDelta|^{-\eps}\in L^1_{loc}(\nG,\nmuG)$. There is $c\in \R_{>0}$ with
    $a^{ds}\leq c\,\nell^{\eps a}$ for every $a\in \Z_{\geq 0}$, so for every $y\in \nGrss$
    $$\max(0,\nval(\nDelta(y)))^{ds}\leq c\,\nell^{\eps\, \nval(\nDelta(y))}=c\,|\nDelta(y)|^{-\eps},$$
    and the right hand side is integrable on $X$.
\end{proof}

\RamiE{
We will \EitanD{prove} the following equivalent formulation of \Cref{thm:A}:
\begin{theorem}\label{thm:A.bud}
        Let $\pi$ be an irreducible tempered representation of $\nG$.  Let $m$ be a matrix coefficient of $\pi$ with $m(1)\neq 0$. 
        Then there is 
        a linear function  $\beta\in \N[\EitanD{\bfx}]$  
        s.t.  
        for any $t'<t\in (1,\infty)$, if $$\nOmegazeroalpha[\Omega_{\beta}^0](|m|)\in L^t_{loc}(\nG)$$
        then 
        $$\chi_\pi\in L^{t'}_{loc}(\nG).$$
\end{theorem}
}

\begin{proof}
    Let $\beta\in\N[\EitanD{\bfx}]$ be the linear polynomial given by \Cref{thm:B} for $\pi$ and $m$, and let
    $\beta'\in\N[\EitanD{\bfx}]$ be the polynomial given by \Cref{thm:C.bud} for $\alpha:=\beta$. Assume
    $\nOmegazeroalpha[\Omega^0_\beta](|m|)\in L^t_{loc}(\nG)$, and let $s\in(1,\infty)$ be given by
    $\frac{1}{t'}=\frac{1}{s}+\frac{1}{t}$. By \Cref{thm:C},
    $$\ncAzeroalpha[\cA^0_{\beta}](|m|)\leq (\beta'\circ \novGrss)\cdot \nOmegazeroalpha[\Omega^0_{\beta}](|m|),$$
    and by \Cref{lem:ov.Lt} we have $\beta'\circ \novGrss\in L^{s}_{loc}(\nG)$. H\"older's
    inequality therefore gives $\ncAzeroalpha[\cA^0_\beta](|m|)\in L^{t'}_{loc}(\nG)$, and \Cref{thm:B}, applied
    with the exponent $t'$, gives $\nchipi\in L^{t'}_{loc}(\nG)$.
\end{proof}
\appendix
\section{Rectified varieties and the proof of \Cref{lem:shell}}\label{sec:app}
\subsection{Rectified varieties}\label{ssec:app.rect}
We recall \RamiD{some notions from \cite{AGKS0}}.
\begin{defn}
$ $
\begin{enumerate}
    \item A \tdef[simplerect]{simple rectification} of a smooth algebraic \variety\ $\bfX$ over $\nF$ is a closed
    embedding $i:\bfX\to \bA^M$. By a \tdef[rectvariety]{simply rectified variety} we mean a smooth algebraic \variety\
    equipped with a \simplerect.
    \item Let $(\bfX,i)$ be a \rectvariety, let $m\in \Z$ and let $x\in \bfX(\nF)$. Denote
    $$\mdef[nball]{B^{\bfX}_{m}(x)}:=i^{-1}\bigl(i(x)+\varpi^{-m}\cO_F^M\bigr).$$
\end{enumerate}
\end{defn}
Thus $\nball[B^{\bfX}_{m}(x)]$ consists of the points of $\bfX(\nF)$ whose coordinates in the chart differ
from those of $x$ by at most $\nell^{m}$ in absolute value.
\RamiA{
We will use these balls on the regular semi-simple locus $\mdef[nbfGrss]{\bfG^{rss}}$ of $\nbfG$.
}

We will use the following comparison
between these balls and the cosets of the groups $\nGn[G_{-n}]$.
\begin{lemma}[{\cite[\RamiC{Lemma 7.0.8}]{AGKS_eff_rep}}\footnote{The function denoted \RamiC{$ov_{G^{rss}}$} in \cite{AGKS_eff_rep} is
$\max(ov_G,\nval(\nDelta))$ (\cite[Notation 1.4.3]{AGKS_eff_rep}), which differs from ours $\novGrss$ in that
$ov_G$ replaces $\novzeroG$. \RamiC{Here $ov_G$ is as in \cite[Notation 2.2.1(28)]{AGKS_eff_rep}. 
\RamiD{However by \Cref{lem:we.eq} this does not effect the result.}
}}]\label{lem:coset.ball}
Equip $\nbfGrss$ with a \simplerect. Then there is $\mdef[ncball]{c_{ball}}\in \Z_{>0}$ s.t.\
for every $x\in \nGrss$ and every $m\in \Z_{>0}$
$$xG_{-\ncball(m+\novGrss(x))}\subset \nball[B]^{\nbfGrss}_{-m}(x).$$
\end{lemma}

\subsection{Proof of \Cref{lem:shell}}\label{ssec:app.shell}
The map $g\mapsto (\ncI(g),\nDelta(g)^{-1})$ is a closed embedding
$\iota:\nbfGrss\to SL_{N,\nF}\times \bA^1$, and $SL_{N,\nF}\times\bA^1$ is closed in
$\bA^{N^2+1}$; we equip $\nbfGrss$ with the \simplerect\ given by the resulting closed
embedding into an affine space.
\begin{proof}[Proof of \Cref{lem:shell}]
    $ $
    \begin{enumerate}[{Step} 1.]
    \item $\novGrss$ is constant on small balls.\\
    Since $\nDelta$ is a regular function on $\nbfG$, there is $c_\Delta\in \Z_{>0}$ s.t.
    \begin{equation}\label{lem:shell:1}
    \nval(\nDelta(g))\geq -c_\Delta(\novzeroG(g)+1)\qquad\text{for every } g\in \nG.
    \end{equation}
    Let $z\in \nGrss$ \RamiA{and} $m\in \Z_{>0}$.
\RamiA{
    We will show that:
\begin{equation}\label{lem:shell:2}   \novGrss|_{\nball[B]^{\RamiA{\nbfGrss}}_{-m}(z)}\equiv \novGrss(z)\qquad\text{whenever } m> c_\Delta(\novGrss(z)+1).
    \end{equation}
    }
    \RamiA{L}et $y\in \nball[B]^{\RamiA{\nbfGrss}}_{-m}(z)$. By the definition of the balls,
    $$|\ncI(y)_{ij}-\ncI(z)_{ij}|\leq \nell^{-m}\ \text{ for all } i,j,
    \qquad |\nDelta(y)^{-1}-\nDelta(z)^{-1}|\leq \nell^{-m}.$$
    We have $\max_{ij}|\ncI(z)_{ij}|=\nell^{\novzeroG(z)}\geq 1>\nell^{-m}$, so by the ultrametric
    inequality     $\max_{ij}|\ncI(y)_{ij}|=\max_{ij}|\ncI(z)_{ij}|$, that is
    \begin{equation}\label{eq:ovG.const}
        \novzeroG(y)=\novzeroG(z).
    \end{equation} 
    If moreover $m> c_\Delta(\novGrss(z)+1)$ then, by
    \eqref{lem:shell:1} and $\novzeroG\leq \novGrss$,
    $$|\nDelta(z)^{-1}|=\nell^{\nval(\nDelta(z))}\geq \nell^{-c_\Delta(\novGrss(z)+1)}>\nell^{-m},$$
    so again by the ultrametric inequality $|\nDelta(y)^{-1}|=|\nDelta(z)^{-1}|$, that is
    $\nval(\nDelta(y))=\nval(\nDelta(z))$. 
    \RamiA{This together with \eqref{eq:ovG.const} implies \eqref{lem:shell:2}}.
    \item\label{stp:right.inv} \RamiA{$\novGrss$ is constant on $xG_{-n}$.\\
    Put $\ncsh:=\ncball(c_\Delta+2)$. Let $x\in \nGrss$, 
    and let $n\geq \ncsh(\RamiA{\novGrss(x)}+1)$.
    We will show that
    $\novGrss$ is constant on $xG_{-n}$.    
    Indeed,
$$xG_{-n}\subset xG_{-\ncball(c_\Delta(\novGrss(x)+1)+1+\novGrss(x))}
\overset{\text{Lem \ref{lem:coset.ball}}}{\subset} \nball[B]^{\RamiA{\nbfGrss}}_{-(c_\Delta(\novGrss(x)+1)+1)}(x).$$
The assertion follows now from \eqref{lem:shell:2}.}


    \item \RamiA{Completion of the proof}.\\
    \RamiA{It is easy to see that $\novzeroG$ is $\nGn[G_0]$-bi-invariant. Therefore}
    $\novGrss$ is invariant under
    conjugation by $\nGn[G_0]$. 
    \RamiA{Let $x,n$ be as in the previous step and} let $k_1,k_2\in \nGn[G_{-n}]$. 
    \RamiA{We have
$$\novGrss(k_1xk_2)
=\novGrss(k_1^{-1}k_1xk_2k_1)=
\novGrss(xk_2k_1)
\overset{\text{Step \ref{stp:right.inv}}}{=}\novGrss(x).$$
    }
    \end{enumerate}
\end{proof}
\begingroup
  \let\clearpage\relax
  \let\cleardoublepage\relax 
  \printindex
\endgroup

\bibliographystyle{alpha}
\bibliography{Ramibib}
\end{document}